\documentclass[a4paper,11pt,reqno]{amsart}
\usepackage[utf8]{inputenc}
\usepackage{amsmath,amsthm,amssymb,mathtools}
\usepackage{euscript}
\usepackage[shortlabels]{enumitem}
\usepackage{xcolor}
\usepackage[%
driverfallback=dvipdfmx,
colorlinks=true,
linkcolor=blue!50!black,
citecolor=blue!50!black,
urlcolor=blue!50!black]{hyperref}
\usepackage[capitalize,nameinlink]{cleveref}
\newtheorem{theorem}{Theorem}[section]
\numberwithin{equation}{section}
\newtheorem{proposition}[theorem]{Proposition}
\newtheorem{lemma}[theorem]{Lemma}
\newtheorem{corollary}[theorem]{Corollary}
\theoremstyle{definition}
\newtheorem{definition}[theorem]{Definition}

\newtheorem{remark}[theorem]{Remark}

\newcommand{\C}{\mathbb{C}}
\newcommand{\R}{\mathbb{R}}
\newcommand{\D}{\mathbb{D}}
\newcommand{\Stn}{\EuScript{S}\mathrm{tn}}
\newcommand{\Oka}{\EuScript{O}\mathrm{ka}}
\newcommand{\Top}{\EuScript{T}\mathrm{op}}
\newcommand{\cO}{\mathcal{O}}
\newcommand{\cC}{\mathcal{C}}
\newcommand{\cA}{\mathcal{A}}
\newcommand{\cU}{\mathcal{U}}
\newcommand{\cV}{\mathcal{V}}
\newcommand{\cW}{\mathcal{W}}
\newcommand{\pr}{\mathrm{pr}}
\DeclareMathOperator{\ret}{ret}
\DeclareMathOperator{\res}{res}

\begin{document}

\title{Mapping spaces from Stein manifolds to Oka manifolds}

\author[T. Miyazaki]{Taichi Miyazaki}
\address{Joint Graduate School of Mathematics for Innovation, Kyushu University, Fukuoka 819-0395, Japan}
\email{miyazaki.taichi.478@s.kyushu-u.ac.jp}
\author[R. Uchimoto]{Ryo Uchimoto}
\address{Joint Graduate School of Mathematics for Innovation, Kyushu University, 744 Motooka, Nishi-ku, Fukuoka 819-0395, Japan}
\email{uchimoto.ryo.387@s.kyushu-u.ac.jp}

\begin{abstract}
We prove that for every Stein manifold $X$ and every Oka manifold $Y$ the inclusion of the space $\cO(X,Y)$ of holomorphic maps into the space $\cC(X,Y)$ of continuous maps, both endowed with the compact-open topology, is a cofibration that is homotopic to a homeomorphism. Hence the two spaces are homeomorphic, and $\cO(X,Y)$ is a strong deformation retract of $\cC(X,Y)$.
\end{abstract}

\maketitle

\section{Introduction}\label{sec:intro}

For a Stein manifold $X$ and an Oka manifold $Y$ \cite[Definition 5.4.1]{Fo3}, the inclusion $\iota\colon\cO(X,Y)\hookrightarrow\cC(X,Y)$ of the space of holomorphic maps into the space of continuous maps is a weak homotopy equivalence \cite[Corollary 5.5.6]{Fo3}, and \cite[Problem 5.5.8]{Fo3} asks whether it is a homotopy equivalence. L\'arusson \cite{La} indeed proved that $\cO(X,Y)$ is a strong deformation retract of $\cC(X,Y)$ when $X$ admits a strongly plurisubharmonic Morse exhaustion function with finitely many critical points.

In this paper we show that $\iota$ is always homotopic to a homeomorphism and $\cO(X,Y)$ is always a strong deformation retract of $\cC(X,Y)$. Throughout, all manifolds are second countable and Hausdorff, and $\cC(X,Y)$ and its closed subspace $\cO(X,Y)$ carry the compact-open topology, which is the topology of uniform convergence on compact sets. Both spaces are metrizable. Our main result is the following.

\newcommand{\MainTheoremStatement}{%
For every Stein manifold $X$ and every Oka manifold $Y$ the inclusion $\cO(X,Y)\hookrightarrow\cC(X,Y)$ is a (Hurewicz) cofibration that is homotopic to \mbox{a homeomorphism}.%
}

\begin{theorem}[$=$~\cref{thm:main-restated}]\label[theorem]{thm:main}
\MainTheoremStatement
\end{theorem}

\begin{corollary}\label[corollary]{cor:homeo}
For every Stein manifold $X$ and every Oka manifold $Y$ the spaces $\cC(X,Y)$ and $\cO(X,Y)$ are homeomorphic.
\end{corollary}

\begin{corollary}\label[corollary]{cor:sdr}
For every Stein manifold $X$ and every Oka manifold $Y$ the space $\cO(X,Y)$ is a strong deformation retract of $\cC(X,Y)$.
\end{corollary}

\Cref{cor:sdr} answers \cite[Problem 5.5.8]{Fo3} for maps from Stein manifolds to Oka manifolds. In the proof we construct the strong deformation retraction directly, and the homotopy extension property is derived from it (\cref{subsec:proofA}). In \cref{sec:natural} we show that the retractions and the homeomorphisms are natural up to homotopy, but cannot be chosen to be natural.

The proof compares the two mapping spaces along a strongly pseudoconvex exhaustion of $X$. For each step after the first, the criterion in \cite[Theorem 7.4.3]{Sa} reduces the proof of \cref{prop:r} to a local extension problem for families parametrized by spheres. We solve this problem by parametric Mergelyan approximation \cite[Theorem 4.3 and Remark 4.4]{Fo4}, interpolation in a Stein neighborhood of a graph, and the parametric Oka principle with approximation and interpolation (POPAI) \cite[Theorem 5.4.4]{Fo3}.

\subsection*{Organization}
\Cref{sec:prelim} collects facts on ANRs, $\ell^2$-manifolds, restriction maps, and holomorphic approximation. \Cref{sec:telescope} proves the general results, \cref{thm:A,thm:B}, and introduces the exhaustion of $X$ and the corresponding spaces of maps. In \cref{sec:extension} we extend families of holomorphic maps with control on a compact set. We use these extensions in \cref{sec:fhe} to prove the fine homotopy equivalences. \Cref{sec:proof} verifies the hypotheses of \cref{thm:A} and completes the proof of \cref{thm:main}. \Cref{sec:natural} discusses naturality.

\section{Preliminaries}\label{sec:prelim}

\subsection{ANRs and fine homotopy equivalences}\label{subsec:anr}
A metrizable space $Z$ is an \emph{ANR} if, for every metric space $X$ and every closed set $X_0\subset X$, every continuous map $X_0\to Z$ extends continuously to a neighborhood of $X_0$ \cite[Definition 10.1]{Du2}. Let $X$ be a topological space and $\cU$ an open cover of a space $Z$. Two maps $f_0,f_1\colon X\to Z$ are \emph{$\cU$-close} if for every $x\in X$ there is $U_x\in\cU$ with $f_0(x),f_1(x)\in U_x$. A homotopy $f_t\colon X\to Z$ $(t\in[0,1])$ is a \emph{$\cU$-homotopy} if for every $x\in X$ there is $U_x\in\cU$ with $f_t(x)\in U_x$ for all $t\in[0,1]$. An open cover $\cW$ of $Z$ is a \emph{star refinement} of an open cover $\cV$ of $Z$ if for each $W\in\cW$ the union of all members of $\cW$ that meet $W$ is contained in a single member of $\cV$. 
\begin{remark}\label[remark]{rem:anr}
We use the following facts.
\begin{enumerate}[label=(\arabic*),leftmargin=3em]
\item\label{A1} An ANR $Z$ is a neighborhood retract of every metric space containing it as a closed subset \cite[Theorem 12.1]{Du2}. Embedding $Z$ as a closed subset of its convex hull $\widehat Z$ in the Banach space of bounded continuous functions on $Z$ \cite[2.7]{Du2}, we may fix an open set $U\subset\widehat Z$ containing $Z$ and a retraction $\ret\colon U\to Z$.
\item\label{A2} If $Z$ is an ANR, then for every open cover $\cU$ of $Z$ there is an open cover $\cV$ of $Z$ such that any two $\cV$-close maps $f_0,f_1\colon X\to Z$ from a topological space $X$ are $\cU$-homotopic. Indeed, if every member of $\cV$ is the intersection with $Z$ of a convex set whose closure lies in $U$ and is mapped by $\ret$ into a member of $\cU$, then $f_t(x)\coloneqq\ret((1-t)f_0(x)+tf_1(x))$ defines such a homotopy.
\end{enumerate}
\end{remark}

An \emph{$\ell^2$-manifold} is a separable metrizable space that is locally homeomorphic to $\ell^2$. Every $\ell^2$-manifold is an ANR.

\begin{definition}
A map $f\colon X\to Z$ of metrizable spaces is a \emph{fine homotopy equivalence} if for every open cover $\cU$ of $Z$ there is a map $g\colon Z\to X$ such that $f\circ g$ is $\cU$-homotopic to $\mathrm{id}_Z$ and $g\circ f$ is $f^{-1}(\cU)$-homotopic to $\mathrm{id}_X$. It is a \emph{near-homeomorphism} if for every open cover $\cU$ of $Z$ there is a homeomorphism $X\to Z$ that is $\cU$-close to $f$. Surjectivity of $f$ is not assumed.
\end{definition}

\begin{theorem}[{Ferry \cite[Theorem 3.4]{Fe}}]\label[theorem]{thm:fhe}
Every fine homotopy equivalence between $\ell^2$-manifolds is a near-homeomorphism.
\end{theorem}
\noindent Our definition of a fine homotopy equivalence is the one in \cite[p.~102]{Fe}, where surjectivity is not assumed either. In the non-locally compact setting fine homotopy equivalences are in general not surjective.

Every separable infinite-dimensional Banach space is homeomorphic to $\ell^2$ (Anderson and Kadec, see \cite[Appendix to \S6]{To2}), so separable Banach manifolds modeled on infinite-dimensional spaces are $\ell^2$-manifolds.

\begin{lemma}\label[lemma]{lem:product}
Let $Z$ be a separable completely metrizable ANR. Then $Z\times\ell^2$ is an $\ell^2$-manifold.
\end{lemma}

\begin{proof}
For infinite $Z$ this is Toru\'nczyk's product theorem \cite[Theorem 4.3, $i=1$]{To1}, since $Z$
has countable density. For finite $Z$ the product is a disjoint union of copies of $\ell^2$.
\end{proof}

\begin{lemma}\label[lemma]{lem:hep}
Let $X$ be a metric space, $X_0\subset X$ a closed subset, $Z$ an ANR, and $\cU$ an open cover of $Z$. Let $f_t\colon X_0\to Z$ $(t\in[0,1])$ be a $\cU$-homotopy such that $f_0$ has a continuous extension $f_0\colon X\to Z$. Then there is a $\cU$-homotopy $F_t\colon X\to Z$ $(t\in[0,1])$ such that
\begin{itemize}
\item $F_0=f_0$,
\item $F_t|_{X_0}=f_t$ for all $t\in[0,1]$.
\end{itemize}
\end{lemma}

\begin{proof}
Since $Z$ is an ANR, the map from the closed subset $(X\times\{0\})\cup(X_0\times[0,1])$ of $X\times[0,1]$ to $Z$ that sends $(x,t)$ to $f_t(x)$ has an extension $\hat f$ to an open neighborhood of this subset.
For $x\in X_0$ choose $U_x\in\cU$ containing $f_t(x)$ for all $t\in[0,1]$. Since $[0,1]$ is compact, there is an open neighborhood $V_x$ of $x$ such that $V_x\times[0,1]$ lies in the domain of $\hat f$ and $\hat f(V_x\times[0,1])\subset U_x$. Let $V\coloneqq\bigcup_{x\in X_0}V_x$, and let $\chi\colon X\to[0,1]$ be a continuous function with $\chi=1$ on $X_0$ and $\operatorname{supp}\chi\subset V$. Define
\[
F_t(x)\coloneqq\hat f(x,\chi(x)t)\qquad(x\in X,\ t\in[0,1]).
\]
This is well defined since $\chi=0$ on $X\setminus V$. Clearly $F_0=f_0$ and $F_t|_{X_0}=f_t$. For $x\in V$, choose $a\in X_0$ with $x\in V_a$. Then $F_t(x)\in U_a$ for all $t$, while the tracks outside $V$ are constant. Thus $F_t$ is a $\cU$-homotopy.
\end{proof}

\begin{lemma}\label[lemma]{lem:sdr}
Let $Z_1$ be a metrizable space, $Z_2$ an ANR, $Z_2'\subset Z_2$ a closed subset that is an ANR, $p\colon Z_2\to Z_1$ a map, and $\cU_0$ an open cover of $Z_1$. Assume that for every open cover $\cU$ of $Z_1$ there are a $p^{-1}(\cU)$-homotopy $H_t\colon Z_2\to Z_2$ $(t\in[0,1])$ and a $(p|_{Z_2'})^{-1}(\cU)$-homotopy $H'_t\colon Z_2'\to Z_2'$ $(t\in[0,1])$ such that
\begin{itemize}
\item $H_0=\mathrm{id}_{Z_2}$ and $H_1(Z_2)\subset Z_2'$,
\item $H'_0=\mathrm{id}_{Z_2'}$ and $H'_1=H_1|_{Z_2'}$.
\end{itemize}
Then there is a $p^{-1}(\cU_0)$-homotopy $R_t\colon Z_2\to Z_2$ $(t\in[0,1])$ such that
\begin{itemize}
\item $R_0=\mathrm{id}_{Z_2}$,
\item $R_t|_{Z_2'}=\mathrm{id}_{Z_2'}$ for all $t\in[0,1]$,
\item $R_1(Z_2)\subset Z_2'$.
\end{itemize}
\end{lemma}

\begin{proof}
Let $\cU_1$, $\cU_2$, $\cU_3$ be open covers of $Z_1$ such that $\cU_{i+1}$ is a star refinement of $\cU_i$ for $i=0,1,2$ \cite[2.1, 2.2]{Du2}, and take homotopies $H_t\colon Z_2\to Z_2$ and $H'_t\colon Z_2'\to Z_2'$ for $\cU_3$. By \cref{lem:hep}, the homotopy $H'_{1-t}\colon Z_2'\to Z_2'$ extends to a $(p|_{Z_2'})^{-1}(\cU_3)$-homotopy $Z_2\to Z_2'$ from $H_1$ to a retraction $r\colon Z_2\to Z_2'$. Concatenating $H_t$ with it, we obtain a homotopy $h_t\colon Z_2\to Z_2$ from $\mathrm{id}_{Z_2}$ to $r$ such that for every $x\in Z_2$ the set $\{p(h_t(x)):0\le t\le1\}$ lies in the union of two intersecting members of $\cU_3$. Therefore, $h_t\colon Z_2\to Z_2$ is a $p^{-1}(\cU_2)$-homotopy.

Define $h'_t\colon Z_2\to Z_2$ $(t\in[0,1])$ by
\[
h'_t(x)\coloneqq
\begin{cases}
h_{2t}(x),&0\le t\le\tfrac12,\\
h_{2-2t}\big(r(x)\big),&\tfrac12\le t\le1.
\end{cases}
\]
The two formulas agree at $t=1/2$ since $h_1(r(x))=r(r(x))=r(x)$.
Thus $h'_t$ joins $\mathrm{id}_{Z_2}$ to $r$.
For each $x\in Z_2$, the projections under $p$ of the two halves of the path lie in members of
$\cU_2$ that both contain $p(r(x))$. Since $\cU_2$ is a star refinement of $\cU_1$, it follows that
$h'_t$ is a $p^{-1}(\cU_1)$-homotopy.

For $x\in Z_2'$ we have $r(x)=x$, so the second half of the path retraces the first.
We contract these loops relative to their endpoints by the homotopy
\[
f_s\colon Z_2'\times[0,1]\to Z_2\quad(s\in[0,1]),\qquad
f_s(x,t)\coloneqq h_{(1-s)\min\{2t,\,2-2t\}}(x).
\]
Indeed, $f_0(x,t)=h'_t(x)$ and $f_1(x,t)=f_s(x,0)=f_s(x,1)=x$. For each $x\in Z_2'$ the set $\{f_s(x,t):s,t\in[0,1]\}$ is contained in the track of $h_t(x)$, hence in a member of $p^{-1}(\cU_2)$. The homotopy $f_s$ extends to a homotopy
\[
f_s\colon(Z_2\times\{0,1\})\cup(Z_2'\times[0,1])\to Z_2\quad(s\in[0,1])
\]
by $f_s(x,0)\coloneqq x$ and $f_s(x,1)\coloneqq r(x)$ for $x\in Z_2$.

By \cref{lem:hep}, the homotopy $f_s$ extends to a $p^{-1}(\cU_1)$-homotopy $F_s\colon Z_2\times[0,1]\to Z_2$ $(s\in[0,1])$ with $F_0(x,t)=h'_t(x)$. Since $\cU_1$ is a star refinement of $\cU_0$, the homotopy $R_t\coloneqq F_1(\cdot,t)\colon Z_2\to Z_2$ gives the conclusion.
\end{proof}

\subsection{Restriction maps}\label{subsec:restriction}
We call a map $p\colon\widetilde E\to E$ \emph{locally trivial} if every $x_0\in E$ has an open neighborhood $U$ with a homeomorphism $\tau\colon U\times p^{-1}(x_0)\to p^{-1}(U)$ such that $p\circ\tau=\pr_U$, where $\pr_U\colon U\times p^{-1}(x_0)\to U$ is the projection. The fibers may be empty, and different fibers need not be homeomorphic. For $x\in U$ the map $\tau(x,\cdot)$ is a homeomorphism from $p^{-1}(x_0)$ onto $p^{-1}(x)$.
Such a map has open and closed image. Indeed, if $p^{-1}(x_0)\ne\emptyset$, then all fibers over $U$ are nonempty, and if $p^{-1}(x_0)=\emptyset$, then $p^{-1}(U)=\emptyset$. If $B\subset E$ is any subset, then the restriction $p^{-1}(B)\to B$ of $p$ is again locally trivial, with the restrictions of the maps $\tau$.

In the rest of the paper we regard the target manifold $Y$ as a closed submanifold of some $\R^N$, and we denote by $r_Y\colon U_Y\to Y$ the nearest-point retraction of a tubular neighborhood $U_Y$ of $Y$.

\begin{lemma}\label[lemma]{lem:restriction}
Let $P\subset Q$ be closed subsets of $X$ with $P$ compact, and assume that $P$ has a compact neighborhood $P'$ in $Q$ that retracts onto $P$. Then the restriction map $\res\colon\cC(Q,Y)\to\cC(P,Y)$ is locally trivial.
\end{lemma}

\begin{proof}
Fix a smooth function $\chi\colon[0,\infty)\to[0,1]$ that equals $1$ near $0$ and has small support, and consider
\[
T_t^{y_0,y}(z)\coloneqq r_Y\big(z+t\,\chi(|z-y_0|)(y-y_0)\big)\qquad(t\in[0,1],\ y_0,y,z\in Y).
\]
For $y_0$ in a fixed compact set and $y$ sufficiently close to $y_0$, these maps are well defined and equal to the identity off a common compact set. They converge to the identity in $\mathcal C^1$ there, uniformly in $t$, as $|y-y_0|\to0$. Thus they are local diffeomorphisms. Each is proper and properly homotopic to the identity by varying $t$, so on each component it is a covering inducing a surjection on fundamental groups, hence a diffeomorphism. The inverses depend continuously on the parameters by the inverse function theorem. Moreover $T_1^{y_0,y}(y_0)=y$.

Let $r\colon P'\to P$ be a retraction, and let $\sigma\colon Q\to[0,1]$ be a continuous function with $\sigma=1$ on $P$ and with support in the interior of $P'$ relative to $Q$. Let $\varphi_0\in\cC(P,Y)$. Since $\varphi_0(P)$ is compact, we obtain an open neighborhood $\mathcal U(\varphi_0)\subset\cC(P,Y)$ of $\varphi_0$ such that $T_t^{\varphi_0(x),\varphi(x)}$ $(t\in[0,1])$ is a diffeomorphism for each $x\in P$ and $\varphi\in\mathcal U(\varphi_0)$. Define $T\colon\mathcal U(\varphi_0)\times\cC(Q,Y)\to\cC(Q,Y)$ and $S\colon\res^{-1}(\mathcal U(\varphi_0))\to\cC(Q,Y)$ by
\[
T(\varphi,f)(x)\coloneqq
\begin{cases}
f(x),&x\in Q\setminus P',\\
T_{\sigma(x)}^{\varphi_0(r(x)),\varphi(r(x))}\big(f(x)\big),&x\in P',
\end{cases}
\]
\[
S(g)(x)\coloneqq
\begin{cases}
g(x),&x\in Q\setminus P',\\
\big(T_{\sigma(x)}^{\varphi_0(r(x)),g(r(x))}\big)^{-1}\big(g(x)\big),&x\in P'.
\end{cases}
\]
These maps are continuous because of the support condition on $\sigma$. For $x\in P$ we have $\sigma(x)=1$ and $r(x)=x$. Hence $T(\varphi,f)|_P=\varphi$ if $f|_P=\varphi_0$, and $S(g)|_P=\varphi_0$ for every $g\in\res^{-1}(\mathcal U(\varphi_0))$. Moreover $T(g|_P,S(g))=g$, and $S(T(\varphi,f))=f$ if $f|_P=\varphi_0$. In particular, if $\varphi_0\notin\res(\cC(Q,Y))$, then $\res^{-1}(\mathcal U(\varphi_0))=\emptyset$. In every case
\[
\mathcal U(\varphi_0)\times\res^{-1}(\varphi_0)\to\res^{-1}(\mathcal U(\varphi_0)),\qquad(\varphi,f)\mapsto T(\varphi,f),
\]
is a homeomorphism commuting with the projections to $\mathcal U(\varphi_0)$, with inverse $g\mapsto(g|_P,S(g))$.
\end{proof}

If $Q$ is compact, then $\cC(Q,Y)$ is a separable Banach manifold, with charts $f\mapsto(x\mapsto\pi_{\varphi(x)}(f(x)-\varphi(x)))$ near $\varphi$, where $\pi_y$ is the orthogonal projection of $\R^N$ onto $T_yY$. In particular $\cC(Q,Y)$ is an ANR. In the situation of \cref{lem:restriction} every nonempty fiber $\res^{-1}(\varphi_0)$ is then a retract of the open subset $\res^{-1}(\mathcal U(\varphi_0))\cong\mathcal U(\varphi_0)\times\res^{-1}(\varphi_0)$ of $\cC(Q,Y)$, hence a separable completely metrizable ANR. Moreover, for every subset $B\subset\cC(P,Y)$, for instance the set of maps that are holomorphic on the interior of a subset of $P$, the restriction $\res^{-1}(B)\to B$ is locally trivial with the same fibers.

\subsection{Approximation and Stein neighborhoods of graphs}
For a compact set $K\subset X$ we denote by $\cA(K,Y)$ the space of continuous maps $K\to Y$ that are holomorphic on $K^\circ$, with the topology of uniform convergence. For maps $f,g\colon K\to Y$ we write $d_K(f,g)\coloneqq\sup_{x\in K}|f(x)-g(x)|$. A compact set in a complex manifold is a \emph{Stein compact} if it has a basis of open Stein neighborhoods. Following \cite[Definition 5]{FFW}, a compact set $S=K\cup M$ is \emph{admissible} if $S$ and $K$ are Stein compacts and $M=S\setminus K$ is a totally real submanifold. It is \emph{strongly admissible} if moreover $K$ is the closure of a strongly pseudoconvex Stein domain, possibly disconnected. We allow $M=\emptyset$.

\begin{theorem}\label[theorem]{thm:approx}
Let $S$ be a strongly admissible set in a complex manifold $X$.
\begin{enumerate}[label=(\alph*)]
\item \textup{(Forn{\ae}ss, Forstneri\v{c}, and Wold \cite[Corollary 9]{FFW})} Every $\varphi\in\cA(S,Y)$ is a uniform limit on $S$ of maps holomorphic on neighborhoods of $S$.
\item \textup{(Poletsky \cite[Theorem 3.1]{Po}, see also \cite[Theorem 32]{FFW})} The graph of every $\varphi\in\cA(S,Y)$ has a basis of open Stein neighborhoods in $X\times Y$. Indeed, $S$ is a Stein compact, and (a) gives the local approximability required by Poletsky's theorem.
\item \textup{(Forstneri\v{c} \cite[Theorem 4.3 and Remark 4.4]{Fo4})} Let $P$ be a compact Hausdorff space and $f\colon P\to\cA(S,Y)$ continuous. For every $\varepsilon>0$ there are an open neighborhood $N$ of $S$ and a continuous map $h\colon P\to\cO(N,Y)$ such that $d_S(h(p),f(p))<\varepsilon$ for every $p\in P$.
\end{enumerate}
Moreover, if $S$ is the closure of a relatively compact strongly pseudoconvex domain with $\mathcal C^2$ boundary in a Stein manifold, then $\cA(S,Y)$ is a complex Banach manifold \textup{(Drinovec Drnov\v{s}ek and Forstneri\v{c} \cite[Theorem 1.1]{DF1}, see also \cite[Theorem 1.1]{Fo2})}.
\end{theorem}

In (c), when $\dim X=1$, the scalar Mergelyan property required in \cite[Theorem 4.3]{Fo4} follows from (a) with target $\C$. For higher dimensions we use \cite[Remark 4.4]{Fo4}. The Riemannian distance induced by our embedding of $Y$ dominates the distance $|y-y'|$ in $\R^N$. The approximation is uniform on $S$, and the common neighborhood of holomorphy may depend on $f$ and $\varepsilon$.

\section{The telescope}\label{sec:telescope}

In \cref{subsec:tower,subsec:lift,subsec:comparison,subsec:proofA,subsec:step} we consider general metrizable spaces, and no complex analysis is used. The inverse sequences to which the results are applied are introduced in \cref{subsec:exhaustion}.

\subsection{Towers}\label{subsec:tower}
Locally trivial maps are defined in \cref{subsec:restriction}.
Let $(E_k,p_{k,i})$ be an inverse system over the nonnegative integers of separable completely metrizable spaces $E_k$ and continuous maps $p_{k,i}\colon E_i\to E_k$, $k\le i$, and let $F_k\subset E_k$ be closed subsets. We call $(E_k,p_{k,i},F_k)$ a \emph{tower} if the following hold.
\begin{itemize}
\item $E_0$ is a point.
\item $E_0=F_0$.
\item $p_{k,i}(F_i)\subset F_k$ for $k\le i$.
\item $p_k\coloneqq p_{k,k+1}\colon E_{k+1}\to E_k$ is locally trivial for every $k\ge0$.
\end{itemize}
Let
\[
E_\infty\coloneqq\varprojlim E_k\subset\prod_{k\ge0}E_k,\qquad F_\infty\coloneqq\varprojlim F_k\subset\prod_{k\ge0}F_k
\]
be the inverse limits. Write $p_{k,\infty}\colon E_\infty\to E_k$ for the projection onto the $k$-th coordinate and put $F_k^{(i)}\coloneqq p_{k,i}^{-1}(F_k)$ for $k\le i\le\infty$. At each step $k\ge0$ we use the notation
\[
 U_k\coloneqq F_{k+1}\subset V_k\coloneqq F_k^{(k+1)},\qquad
 \iota_k\colon U_k\hookrightarrow V_k.
\]

\begin{theorem}\label[theorem]{thm:A}
Let $(E_k,p_{k,i},F_k)$ be a tower such that $U_k$ and $V_k$ are ANRs for every $k\ge0$, and assume the following condition.
\begin{enumerate}[label=($\ast$),leftmargin=3em]
\item\label{T2} For every $k\ge0$ and every open cover $\cU$ of $F_k$ there is a $(p_k|_{V_k})^{-1}(\cU)$-homotopy $h_t\colon V_k\to V_k$ $(t\in[0,1])$ such that $h_0=\mathrm{id}_{V_k}$ and $h_1\colon V_k\to U_k$ is a homeomorphism.
\end{enumerate}
Then there are homotopies $H_t,R_t\colon E_\infty\to E_\infty$ $(t\in[0,1])$ such that
\begin{itemize}
\item $H_0=R_0=\mathrm{id}_{E_\infty}$,
\item $H_1\colon E_\infty\to F_\infty$ is a homeomorphism,
\item $R_t|_{F_\infty}=\mathrm{id}_{F_\infty}$ for all $t\in[0,1]$ and $R_1(E_\infty)\subset F_\infty$.
\end{itemize}
In particular, the inclusion $F_\infty\hookrightarrow E_\infty$ is a cofibration that is homotopic to a homeomorphism.
\end{theorem}

\subsection{Lifting homotopies through locally trivial maps}\label{subsec:lift}

\begin{lemma}\label[lemma]{lem:lift}
Let $p\colon\widetilde E\to E$ be a locally trivial map of separable metrizable spaces and $F\subset E$ a subset. Let $H_t\colon E\to E$ $(t\in[0,1])$ be a homotopy such that $H_0=\mathrm{id}_E$ and $H_1(E)\subset F$. Then there is a homotopy $\widetilde H_t\colon\widetilde E\to\widetilde E$ $(t\in[0,1])$ such that
\begin{itemize}
\item $p\circ\widetilde H_t=H_t\circ p$ for all $t\in[0,1]$,
\item $\widetilde H_0=\mathrm{id}_{\widetilde E}$,
\item $\widetilde H_1(\widetilde E)\subset p^{-1}(F)$.
\end{itemize}
If $H_1\colon E\to F$ is a homeomorphism, then so is $\widetilde H_1\colon\widetilde E\to p^{-1}(F)$. If $x\in E$ satisfies $H_t(x)=x$ for all $t\in[0,1]$, then
\[
\widetilde H_t|_{p^{-1}(x)}=\mathrm{id}_{p^{-1}(x)}
\qquad\text{for all }t\in[0,1].
\]
\end{lemma}

\begin{proof}
Write $\widetilde E_x=p^{-1}(x)$. By compactness of $[0,1]$, each
point of $E$ has an open neighborhood $V$ and a subdivision
\[
0=t_0<t_1<\cdots<t_m=1
\]
such that, for each $j=1,\dots,m$, the set
$\bigcup_{t\in[t_{j-1},t_j]}H_t(V)$ lies in a single trivializing
neighborhood. Fix one such trivialization for each $j$.
For $x\in V$ and $t\in[t_{j-1},t_j]$, let
\[
T_{V,t}^{(j)}(x)\colon\widetilde E_{H_{t_{j-1}}(x)}
\longrightarrow\widetilde E_{H_t(x)}
\]
be the homeomorphism that preserves the fiber coordinate in the
$j$th trivialization. Starting with $T_{V,0}(x)=\mathrm{id}_{\widetilde E_x}$,
define inductively
\[
T_{V,t}(x)=T_{V,t}^{(j)}(x)\circ T_{V,t_{j-1}}(x)
\qquad(t_{j-1}\le t\le t_j).
\]
Since $T_{V,t_{j-1}}^{(j)}(x)$ is the identity, the formulas agree
at the subdivision points. Thus
$T_{V,t}(x)\colon\widetilde E_x\to\widetilde E_{H_t(x)}$
is a homeomorphism, and both $T_{V,t}(x)$ and its inverse
vary continuously with $(x,t)$.

Since $E$ is separable and metrizable, choose a countable cover
$(V_i)_{i\ge1}$ as above and a locally finite partition of unity
$\psi_i\colon E\to[0,1]$ with $\operatorname{supp}\psi_i\subset V_i$.
Define $s_i\colon E\times[0,1]\to[0,1]$ by
\[
s_0(x,t)\coloneqq 0,\qquad
s_i(x,t)\coloneqq t\sum_{j=1}^i\psi_j(x)\quad(i\ge1).
\]
For $i\ge1$, define
$A_i(x,t)\colon\widetilde E_{h_{i-1}(x,t)}\to\widetilde E_{h_i(x,t)}$ by
\[
A_i(x,t)\coloneqq
\begin{cases}
T_{V_i,s_i(x,t)}(x)\circ T_{V_i,s_{i-1}(x,t)}(x)^{-1}
&\text{if }x\in V_i,\\
\mathrm{id}_{\widetilde E_{h_i(x,t)}}
&\text{if }x\notin\operatorname{supp}\psi_i,
\end{cases}
\]
where $h_i(x,t)\coloneqq H_{s_i(x,t)}(x)$ for $i\ge0$.
The two formulas agree on the overlap, where
$s_{i-1}(x,t)=s_i(x,t)$. Hence $A_i(x,t)$ and its inverse
vary continuously with $(x,t)$.

Fix $x\in E$. By local finiteness, there is an integer $N$ such that
\[
s_i(y,t)=t\qquad\text{for all $y$ near $x$, $i\ge N$, and $t\in[0,1]$.}
\]
Thus $A_i(y,t)$ is the identity for $i>N$. Since $h_0(x,t)=x$
and $h_N(x,t)=H_t(x)$, the homeomorphism
\[
T_t(x)\coloneqq A_N(x,t)\circ\cdots\circ A_1(x,t)
\colon\widetilde E_x\longrightarrow\widetilde E_{H_t(x)}
\]
is independent of the choice of $N$. The same formula holds throughout
a neighborhood of $x$, so $T_t(x)$ and its inverse vary continuously
with $(x,t)$.

For $\tilde x\in\widetilde E$ set
$\widetilde H_t(\tilde x)=T_t(p(\tilde x))(\tilde x)$.
This lifts $H_t$ and starts at the identity. If $H_t(x)=x$ for all
$t\in[0,1]$, every factor acts as the identity on $\widetilde E_x$.
If $H_1\colon E\to F$ is a homeomorphism, the continuous inverse of
$\widetilde H_1$ is
\[
p^{-1}(F)\longrightarrow\widetilde E,\qquad
\tilde x\longmapsto T_1\big(H_1^{-1}(p(\tilde x))\big)^{-1}(\tilde x).\qedhere
\]
\end{proof}

For a point $y\in E_\infty\subset\prod_{k\ge0}E_k$ we denote by $y_j\in E_j$ its $j$-th component. For a subset $B^{(m)}\subset E_m$ of a tower and $j\ge m$ we define
\[
B^{(j)}\coloneqq p_{m,j}^{-1}(B^{(m)})\subset E_j,\qquad B^{(\infty)}\coloneqq\varprojlim_{j\ge m}B^{(j)}.
\]
We identify $\varprojlim_{j\ge m}E_j$ with $E_\infty$, since the components with index $j<m$ of a point of $E_\infty$ are determined by its component with index $m$. Thus $B^{(\infty)}=\{x\in E_\infty:x_m\in B^{(m)}\}$, and we write its points as $x=(x_j)_{j\ge m}$.

\begin{lemma}\label[lemma]{lem:towerlift}
Let $(E_k,p_{k,i},F_k)$ be a tower, let $m\ge0$ and $C^{(m)}\subset B^{(m)}\subset E_m$. Let $H^{(m)}_t\colon B^{(m)}\to B^{(m)}$ $(t\in[0,1])$ be a homotopy such that $H^{(m)}_0=\mathrm{id}_{B^{(m)}}$ and $H^{(m)}_1(B^{(m)})\subset C^{(m)}$. Then there are homotopies $H^{(j)}_t\colon B^{(j)}\to B^{(j)}$ $(t\in[0,1])$, $m<j\le\infty$, such that for all $t\in[0,1]$:
\begin{itemize}
\item $H^{(j)}_0=\mathrm{id}_{B^{(j)}}$ and $H^{(j)}_1(B^{(j)})\subset C^{(j)}$ for $m<j\le\infty$,
\item $p_j\circ H^{(j+1)}_t=H^{(j)}_t\circ p_j$ for $m\le j<\infty$,
\item $H^{(\infty)}_t(x)=\big(H^{(j)}_t(x_j)\big)_{j\ge m}$ for $x=(x_j)_{j\ge m}\in B^{(\infty)}$.
\end{itemize}
If $H^{(m)}_1\colon B^{(m)}\to C^{(m)}$ is a homeomorphism, then so are the maps $H^{(j)}_1\colon B^{(j)}\to C^{(j)}$ for $m<j\le\infty$. If $H^{(m)}_t$ is the identity on $C^{(m)}$ for all $t$, then $H^{(j)}_t$ is the identity on $C^{(j)}$ for all $t$ and $m<j\le\infty$.
\end{lemma}

\begin{proof}
Suppose that $H^{(j)}_t\colon B^{(j)}\to B^{(j)}$ has been constructed. The restriction $p_j|_{B^{(j+1)}}\colon B^{(j+1)}\to B^{(j)}$ is locally trivial. Applying \cref{lem:lift} to this map gives a homotopy $H^{(j+1)}_t\colon B^{(j+1)}\to B^{(j+1)}$ with the required properties. Here $C^{(j+1)}=p_j^{-1}(C^{(j)})$. Since the maps $H^{(j)}_t$ commute with the maps $p_j$, we can define
\[
H^{(\infty)}_t(x)\coloneqq\big(H^{(j)}_t(x_j)\big)_{j\ge m}\qquad(x=(x_j)_{j\ge m}\in B^{(\infty)},\ t\in[0,1]).
\]
This is continuous in $(x,t)$, since its components are. If the maps $H^{(j)}_1\colon B^{(j)}\to C^{(j)}$ are homeomorphisms, then their inverses also commute with the maps $p_j$, and $y\mapsto\big((H^{(j)}_1)^{-1}(y_j)\big)_{j\ge m}$ is a continuous map $C^{(\infty)}\to B^{(\infty)}$ inverse to $H^{(\infty)}_1$.
\end{proof}

\subsection{Comparing inverse limits}\label{subsec:comparison}

\begin{lemma}\label[lemma]{lem:comparison}
Let $(X_k,d_k)$ be complete metric spaces and let $u_k,v_k\colon X_{k+1}\to X_k$ be
$1$-Lipschitz maps such that
\[
 d_k(u_k(x),v_k(x))\le 2^{-k}\qquad(k\ge0,\ x\in X_{k+1}).
\]
For $j<k$ put
\[
 u_{j,k}\coloneqq u_j\circ\cdots\circ u_{k-1}\colon X_k\to X_j,\qquad
 v_{j,k}\coloneqq v_j\circ\cdots\circ v_{k-1}\colon X_k\to X_j,
\]
and set $u_{j,j}=v_{j,j}=\mathrm{id}_{X_j}$. Then the map
\[
 P\colon\varprojlim(X_k,v_k)\longrightarrow\varprojlim(X_k,u_k),
 \qquad P(x)_j\coloneqq\lim_{k\to\infty}u_{j,k}(x_k)
\]
is a homeomorphism whose inverse is obtained by interchanging $u_k$ and $v_k$.
\end{lemma}

\begin{proof}
It is clear from the $1$-Lipschitz property and the assumed inequality that $P$ is well defined and continuous.
Interchanging $u_k$ and $v_k$ gives a continuous map
\[
 Q\colon\varprojlim(X_k,u_k)\longrightarrow\varprojlim(X_k,v_k),
 \qquad Q(y)_j\coloneqq\lim_{k\to\infty}v_{j,k}(y_k).
\]
For $x\in\varprojlim(X_k,v_k)$ and $j\le k$, we have $v_{j,k}(x_k)=x_j$, so
\begin{align*}
 d_j\big(v_{j,k}(P(x)_k),x_j\big)
 &\le d_k(P(x)_k,x_k)\\
 &\le\sum_{i=k}^\infty d_i\big(u_i(x_{i+1}),v_i(x_{i+1})\big)
 \le 2^{1-k}.
\end{align*}
Letting $k\to\infty$ gives $Q\circ P=\mathrm{id}$. Similarly, $P\circ Q=\mathrm{id}$.
\end{proof}

\subsection{Proof of \texorpdfstring{\cref{thm:A}}{Theorem 3.1}}\label{subsec:proofA}
We first show that \ref{T2} implies the following condition.
\begin{enumerate}[label=($\ast\ast$),leftmargin=3em]
\item\label{T3} For every $k\ge0$ and every open cover $\cU$ of $F_k$ there is a $(p_k|_{V_k})^{-1}(\cU)$-homotopy $h_t\colon V_k\to V_k$ $(t\in[0,1])$ that is a strong deformation retraction onto $U_k$.
\end{enumerate}
Fix $k\ge0$ and an open cover $\cU$ of $F_k$, and let $p\coloneqq p_k|_{V_k}$. We apply \cref{lem:sdr} to $p$. Let $\cV$ be an open cover of $F_k$, let $\cW$ be a star refinement of $\cV$ \cite[2.1, 2.2]{Du2}, and take a homotopy $h_t$ as in \ref{T2} for $\cW$. Then $h_t$ is a $p^{-1}(\cV)$-homotopy, and the homotopy
\[
h'_t\coloneqq h_1\circ h_t\circ h_1^{-1}\colon U_k\to U_k\qquad(t\in[0,1])
\]
satisfies $h'_0=\mathrm{id}_{U_k}$ and $h'_1=h_1|_{U_k}$. Let $y\in U_k$ and $x\coloneqq h_1^{-1}(y)$, and choose $W\in\cW$ containing $p(h_s(x))$ for all $s\in[0,1]$. For each $t\in[0,1]$ the path $s\to p(h_s(h_t(x)))$ lies in a member of $\cW$ that contains $p(h_t(x))\in W$, and it ends at $p(h'_t(y))$. Hence $p(h'_t(y))$ lies in the union of the members of $\cW$ that meet $W$, which is contained in a member of $\cV$. Thus $h'_t$ is a $(p|_{U_k})^{-1}(\cV)$-homotopy. Since $\cV$ is arbitrary, \cref{lem:sdr} gives a homotopy as in \ref{T3} for $\cU$.

Let $u_k\coloneqq p_k|_{U_k}\colon F_{k+1}\to F_k$. We construct $H_t$ from the homotopies in \ref{T2} and $R_t$ from those in \ref{T3} by the same procedure, which we first describe for $H_t$. We construct
compatible complete metrics $d_k$ on $F_k$ and homeomorphisms
\[
 g_k^{(j)}\colon E_j\to F_k^{(j)}\quad(k\le j\le\infty),
 \qquad g_k\coloneqq g_k^{(k)}\colon E_k\to F_k.
\]
For fixed $k$ these maps commute with the projections in $j$.

Since $F_0^{(j)}=E_j$, take $g_0^{(j)}=\mathrm{id}_{E_j}$ and let $d_0$ be the unique
metric on $F_0$. Given $d_k$ and the maps $g_k^{(j)}$, cover $F_k$ by the open balls of
radius $2^{-k-1}$ with respect to $d_k$. Take a homotopy $h_{k,t}\colon V_k\to V_k$
as in \ref{T2} for this cover. Applying \cref{lem:towerlift} to $h_{k,t}$,
we obtain homotopies
\[
 h_{k,t}^{(j)}\colon F_k^{(j)}\to F_k^{(j)}\qquad(k+1\le j\le\infty).
\]
Since $h_{k,1}^{(j)}(F_k^{(j)})\subset F_{k+1}^{(j)}$, we can define
\[
 g_{k+1}^{(j)}\coloneqq h_{k,1}^{(j)}\circ g_k^{(j)}\colon E_j\to F_{k+1}^{(j)}.
\]
These maps commute with the projections by induction and \cref{lem:towerlift}.
The maps $h_{k,1}^{(j)}\colon F_k^{(j)}\to F_{k+1}^{(j)}$ are homeomorphisms
by the same lemma, so the maps $g_{k+1}^{(j)}$ are homeomorphisms as well.

Let
\[
 v_k\coloneqq g_k\circ p_k\circ g_{k+1}^{-1}\colon F_{k+1}\to F_k.
\]
For $x\in F_{k+1}$ let $w=g_k^{(k+1)}(g_{k+1}^{-1}(x))\in V_k$. Then $v_k(x)=p_k(w)$ and $u_k(x)=p_k(h_{k,1}(w))$. Since the path $t\to p_k\circ h_{k,t}(w)$ lies in an open ball of radius $2^{-k-1}$, we have
\[
 d_k\big(u_k(x),v_k(x)\big)=d_k\big(p_k\circ h_{k,1}(w),p_k\circ h_{k,0}(w)\big)<2^{-k}.
\]

Choose any compatible complete metric $d'_{k+1}$ on $F_{k+1}$, which is closed in $E_{k+1}$.
For $x,y\in F_{k+1}$ set
\[
 d_{k+1}(x,y)\coloneqq
 \max\big\{d'_{k+1}(x,y),d_k(u_k(x),u_k(y)),d_k(v_k(x),v_k(y))\big\}.
\]
This metric is compatible by continuity of the maps
in the formula and complete since it dominates $d'_{k+1}$. Thus $u_k$ and $v_k$ are $1$-Lipschitz. This completes the induction.

To concatenate the lifts, set $t_k=1-2^{-k}$ and define
\[
 H_t\coloneqq h_{k,s}^{(\infty)}\circ g_k^{(\infty)}\colon E_\infty\to E_\infty,\qquad
 s=\frac{t-t_k}{t_{k+1}-t_k}\quad(t_k\le t\le t_{k+1}).
\]
The two formulas at $t_{k+1}$ agree since $h_{k,1}^{(\infty)}\circ g_k^{(\infty)}
=g_{k+1}^{(\infty)}$ and $h_{k+1,0}^{(\infty)}=\mathrm{id}_{F_{k+1}^{(\infty)}}$. Thus $H_0=\mathrm{id}_{E_\infty}$
and $H_t$ is continuous in $(x,t)$ for $t<1$.

For $t_k\le t\le t_{k+1}$ we have $H_t(x)\in F_k^{(\infty)}$. Hence for $j\le k$,
$H_t(x)_j=u_{j,k}(H_t(x)_k)\in F_j$. Since $u_{j,k}$ is $1$-Lipschitz and the
$k$-th coordinate follows a projected track of $h_{k,s}$, we obtain
\[
 d_j\big(H_t(x)_j,H_{t_k}(x)_j\big)
 \le d_k\big(H_t(x)_k,H_{t_k}(x)_k\big)<2^{-k}.
\]
Taking $t=t_{k+1}$ and summing over $k$ shows that these coordinates are uniformly Cauchy.
They therefore converge uniformly to a continuous map into the complete space $F_j$. The limits are compatible, giving $H_1\colon E_\infty\to F_\infty$. The same estimate
bounds the distance to the limit in coordinate $j$ by $2^{-k}+\sum_{i\ge k}2^{-i}$ on
$[t_k,t_{k+1}]$. Hence $H_t$ is continuous at $t=1$ as well.

We have $H_{t_k}(x)_j=u_{j,k}(g_k(x_k))$ for $k\ge j$. Hence $H_1$ is the composite
\[
 E_\infty\xrightarrow{\ (g_k)_k\ }\varprojlim(F_k,v_k)
 \xrightarrow{\ P\ }\varprojlim(F_k,u_k)=F_\infty .
\]
The first map $(g_k)_k$ has inverse $(g_k^{-1})_k$ since
$v_k\circ g_{k+1}=g_k\circ p_k$. The second is a homeomorphism by \cref{lem:comparison}. Thus $H_t$ has the required properties.

The homotopy $R_t$ is obtained by the same procedure from homotopies $h_{k,t}$ as in \ref{T3}, without the maps $v_k$. Thus $d_{k+1}$ is the maximum of the first two terms above, the maps $g_k^{(j)}$ need not be homeomorphisms, and
\[
 R_t\coloneqq h_{k,s}^{(\infty)}\circ g_k^{(\infty)}\colon E_\infty\to E_\infty\quad(t_k\le t\le t_{k+1}),\qquad R_1\coloneqq\lim_{t\to1}R_t,
\]
where $s$ is as above and $g_k^{(j)}$, $h_{k,t}^{(j)}$ now denote the maps obtained in this procedure. The argument for $H_t$ shows that $R_t$ is a homotopy with $R_0=\mathrm{id}_{E_\infty}$ and $R_1(E_\infty)\subset F_\infty$. Since $h_{k,s}$ fixes $U_k$ pointwise, $h_{k,s}^{(\infty)}$ fixes
$F_{k+1}^{(\infty)}\supset F_\infty$ pointwise by \cref{lem:towerlift}. By induction $R_t$ fixes
$F_\infty$ for $t<1$, and hence also at $t=1$.

Finally, the inclusion $F_\infty\hookrightarrow E_\infty$ is homotopic to the homeomorphism $H_1^{-1}\colon F_\infty\to E_\infty$ via $H_t\circ H_1^{-1}$ $(t\in[0,1])$. It is also a cofibration, since for a metric $d$ on $E_\infty$ and $\chi(x)\coloneqq\min\{1,d(x,F_\infty)\}$ a retraction $r\colon E_\infty\times[0,1]\to(E_\infty\times\{0\})\cup(F_\infty\times[0,1])$ is given by
\[
r(x,t)\coloneqq
\begin{cases}
\big(R_{t/\chi(x)}(x),0\big),&t\le\chi(x),\ \chi(x)>0,\\
\big(R_1(x),t-\chi(x)\big),&t\ge\chi(x).
\end{cases}\tag*{$\square$}
\]

\subsection{A criterion for the step}\label{subsec:step}
Following Dold \cite{Do}, we call a map $a\colon F\to Z$ \emph{shrinkable} if there are a map $s\colon Z\to F$ and a homotopy $h_t\colon F\to F$ $(t\in[0,1])$ such that
\begin{itemize}
\item $a\circ s=\mathrm{id}_Z$,
\item $h_0=\mathrm{id}_F$ and $h_1=s\circ a$,
\item $a\circ h_t=a$ for all $t\in[0,1]$.
\end{itemize}
A shrinkable map between metrizable spaces is a fine homotopy equivalence, since the tracks of $h_t$ lie in fibers of $a$. If $a$ is shrinkable, then so is $a\times\mathrm{id}_{\mathcal H}$ for every space $\mathcal H$. The projection $\pr_F\colon F\times\ell^2\to F$ is shrinkable.

\begin{theorem}\label[theorem]{thm:B}
Let $(E_k,p_{k,i},F_k)$ be a tower and $k\ge0$. Suppose that $F_k^{(k+1)}$ and $F_{k+1}$ are $\ell^2$-manifolds and that there are a separable completely metrizable ANR $Z$, a shrinkable map $a\colon F_k^{(k+1)}\to Z$, and a map $c\colon Z\to F_k$ with
\[
c\circ a=p_k|_{F_k^{(k+1)}}.
\]
Assume that one of the following holds.
\begin{enumerate}[label=(\roman*)]
\item $Z$ is an $\ell^2$-manifold and $a\circ\iota_k\colon F_{k+1}\to Z$ is a fine homotopy equivalence.
\item $a\circ\iota_k$ is shrinkable.
\end{enumerate}
Then for every open cover $\cU$ of $F_k$ there is a homotopy $h_t$ as in \ref{T2} of \cref{thm:A}.
\end{theorem}

\begin{proof}
Let $\mathcal H$ be a one-point space in case (i) and $\mathcal H\coloneqq\ell^2$ in case (ii). In both cases $F_k^{(k+1)}\times\mathcal H$, $F_{k+1}\times\mathcal H$, and $Z\times\mathcal H$ are $\ell^2$-manifolds (\cref{lem:product}), and the maps
\begin{align*}
a\times\mathrm{id}_{\mathcal H}&\colon F_k^{(k+1)}\times\mathcal H\to Z\times\mathcal H,&(a\circ\iota_k)\times\mathrm{id}_{\mathcal H}&\colon F_{k+1}\times\mathcal H\to Z\times\mathcal H,\\
\pr_{F_k^{(k+1)}}&\colon F_k^{(k+1)}\times\mathcal H\to F_k^{(k+1)},&\pr_{F_{k+1}}&\colon F_{k+1}\times\mathcal H\to F_{k+1}
\end{align*}
are fine homotopy equivalences.

Let $\mathcal B$ be an arbitrary open cover of $F_k$. By \cref{rem:anr}~\ref{A2} there is an open cover $\cV_1$ of $Z$ such that any two $\cV_1$-close maps into $Z$ are $c^{-1}(\mathcal B)$-homotopic. Let $\cV_0$ be an open star refinement of an open star refinement of $\cV_1$ \cite[2.1, 2.2]{Du2}. By \cref{thm:fhe} there are homeomorphisms
\begin{align*}
\hat a&\colon F_k^{(k+1)}\times\mathcal H\to Z\times\mathcal H,&\widehat{a\circ\iota_k}&\colon F_{k+1}\times\mathcal H\to Z\times\mathcal H,\\
\widehat\pr_{F_k^{(k+1)}}&\colon F_k^{(k+1)}\times\mathcal H\to F_k^{(k+1)},&\widehat\pr_{F_{k+1}}&\colon F_{k+1}\times\mathcal H\to F_{k+1}
\end{align*}
such that
\begin{itemize}
\item $\hat a$ and $\widehat{a\circ\iota_k}$ are $\pr_Z^{-1}(\cV_0)$-close to $a\times\mathrm{id}_{\mathcal H}$ and $(a\circ\iota_k)\times\mathrm{id}_{\mathcal H}$, respectively,
\item $\widehat\pr_{F_k^{(k+1)}}$ is $a^{-1}(\cV_0)$-close to $\pr_{F_k^{(k+1)}}$,
\item $\widehat\pr_{F_{k+1}}$ is $(a\circ\iota_k)^{-1}(\cV_0)$-close to $\pr_{F_{k+1}}$.
\end{itemize}
Put
\[
(H_k)_1\coloneqq\widehat\pr_{F_{k+1}}\circ\big(\widehat{a\circ\iota_k}\big)^{-1}\circ\hat a\circ\big(\widehat\pr_{F_k^{(k+1)}}\big)^{-1}\colon F_k^{(k+1)}\to F_{k+1}.
\]

The maps $a\colon F_k^{(k+1)}\to Z$ and $a\circ(H_k)_1\colon F_k^{(k+1)}\to Z$ are $\cV_1$-close. In fact, let $x\in F_k^{(k+1)}$, $x'\coloneqq(\widehat\pr_{F_k^{(k+1)}})^{-1}(x)$, and $x''\coloneqq(\widehat{a\circ\iota_k})^{-1}(\hat a(x'))$, so that $(H_k)_1(x)=\widehat\pr_{F_{k+1}}(x'')$. Consider the points
\begin{align*}
x_0&\coloneqq a(x)=a\big(\widehat\pr_{F_k^{(k+1)}}(x')\big),\\
x_1&\coloneqq a\big(\pr_{F_k^{(k+1)}}(x')\big)=\pr_Z\big((a\times\mathrm{id}_{\mathcal H})(x')\big),\\
x_2&\coloneqq\pr_Z\big(\hat a(x')\big)=\pr_Z\big(\widehat{a\circ\iota_k}(x'')\big),\\
x_3&\coloneqq\pr_Z\big(((a\circ\iota_k)\times\mathrm{id}_{\mathcal H})(x'')\big)=a\big(\iota_k(\pr_{F_{k+1}}(x''))\big),\\
x_4&\coloneqq a\big(\iota_k(\widehat\pr_{F_{k+1}}(x''))\big)=a((H_k)_1(x))
\end{align*}
of $Z$. Any two consecutive points lie in a common member of $\cV_0$, so, by the construction of $\cV_0$, $x_0$ and $x_4$ lie in a common member of $\cV_1$. Hence there is a homotopy $h'_t\colon F_k^{(k+1)}\to Z$ $(t\in[0,1])$ from $a$ to $a\circ(H_k)_1$ such that for every $x\in F_k^{(k+1)}$ the path $t\mapsto c(h'_t(x))$ lies in a member of $\mathcal B$.

Let $s\colon Z\to F_k^{(k+1)}$ and $h_t\colon F_k^{(k+1)}\to F_k^{(k+1)}$ $(t\in[0,1])$ be as in the definition of a shrinkable map, for the map $a\colon F_k^{(k+1)}\to Z$. We extend $(H_k)_1$ to the homotopy $(H_k)_t\colon F_k^{(k+1)}\to F_k^{(k+1)}$ defined by
\[
(H_k)_t(x)\coloneqq
\begin{cases}
h_{3t}(x),&0\le t\le\tfrac13,\\
s\big(h'_{3t-1}(x)\big),&\tfrac13\le t\le\tfrac23,\\
h_{3-3t}\big((H_k)_1(x)\big),&\tfrac23\le t\le1.
\end{cases}
\]
Then $(H_k)_0=\mathrm{id}_{F_k^{(k+1)}}$, and for $t=1$ the formula gives the homeomorphism $(H_k)_1\colon F_k^{(k+1)}\to F_{k+1}$ defined above. It is easy to check that $p_k((H_k)_t(x))=c(h'_{\tau(t)}(x))$, where
\[
\tau(t)\coloneqq
\begin{cases}
0,&0\le t\le\tfrac13,\\
3t-1,&\tfrac13\le t\le\tfrac23,\\
1,&\tfrac23\le t\le1.
\end{cases}
\]
Thus for each $x$ the path $t\mapsto p_k((H_k)_t(x))$ lies in a member of $\mathcal B$.
This proves the assertion.
\end{proof}

\begin{remark}\label[remark]{rem:scope}
\Cref{thm:A,thm:B} reduce the comparison of $E_\infty$ and $F_\infty$ to properties of the single steps of the tower. In the application below, the fine homotopy equivalence $a\circ\iota_k$ of \cref{thm:B} is the only place where the Oka property of the target enters. The construction of $H_t$ in the proof of \cref{thm:A} is an approximation argument for inverse limits in the spirit of Brown \cite{Br}. The open covers in \ref{T2} allow us to choose the metrics in \cref{lem:comparison} inductively, without assuming compactness of the spaces $E_k$. For weak homotopy equivalences, a general theorem that separates the topological part from the analytic part of the proof of an Oka principle is due to Studer \cite{St}.
\end{remark}

\subsection{The exhaustion}\label{subsec:exhaustion}
From now on until the end of \cref{sec:fhe} we assume that $\dim X\ge1$ and that $Y$ is connected with $\dim Y\ge1$. The general case is reduced to this in \cref{sec:proof}.

Choose a smooth strongly plurisubharmonic Morse exhaustion $\rho$ of $X$ with nice critical points \cite[Theorem 2.4.1, p.~53, and Lemma 3.10.3]{Fo3}. Using small perturbations with disjoint, locally finite supports, constant near the critical points, we may assume the critical values are distinct. At a critical point $p$ of index $i\le n\coloneqq\dim X$ there are centered holomorphic coordinates $z=x+\mathrm{i}y$ in which
\begin{equation}\label{eq:normalform}
\rho(z)=\rho(p)-\sum_{j=1}^i x_j^2+\sum_{j=i+1}^n x_j^2+\sum_{j=1}^n\lambda_j y_j^2,
\end{equation}
where $\lambda_j>1$ for $j\le i$ and $\lambda_j\ge1$ for $j>i$ \cite[Lemma 3.10.1 and Definition 3.10.2]{Fo3}.

Choose regular values $b_1<b_2<\cdots\to\infty$ and put $A_0\coloneqq\emptyset$ and $A_k\coloneqq\{\rho\le b_k\}$ for $k\ge1$. Take $b_1$ just above the minimum so that $A_1$ is a closed ellipsoid centered at the minimum point $p_0$ in \eqref{eq:normalform}. Each interval $(b_k,b_{k+1})$ contains at most one critical value. If it contains $\rho(p)$, take $c\coloneqq\rho(p)-b_k>0$ small enough for the local handle construction of \cite[p.~102]{Fo3} and require $\rho(p)+c\le b_{k+1}$. This is possible since each compact sublevel set contains only finitely many critical points. Each $A_k$ is $\cO(X)$-convex since plurisubharmonic and holomorphic hulls agree on Stein manifolds.

Set $E_k\coloneqq\cC(A_k,Y)$ and $F_k\coloneqq\cA(A_k,Y)$, with restrictions $p_{k,i}\colon E_i\to E_k$ and metrics $d_{A_k}$. Then $E_0=F_0$ is a point. The spaces $E_k$ are closed subspaces of the separable Banach spaces $\cC(A_k,\R^N)$, and $F_k$ is closed in $E_k$. The restrictions are $1$-Lipschitz and map $F_i$ into $F_k$. Local triviality is verified in \cref{sec:proof}. Since every compact subset of $X$ lies in some $A_k^\circ$, restriction identifies the pair $(\cC(X,Y),\cO(X,Y))$ with $(E_\infty,F_\infty)$. In the notation of \cref{subsec:tower},
\begin{align*}
V_k&= F_k^{(k+1)}=\{f\in\cC(A_{k+1},Y):f|_{A_k^\circ}\in\cO(A_k^\circ,Y)\},\\
U_k&=F_{k+1}=\cA(A_{k+1},Y).
\end{align*}

\begin{lemma}\label[lemma]{lem:critfacts}
For $k\ge1$ there is a strongly admissible $\cO(X)$-convex compact set $S_k$ with $A_k\subset S_k\subset A_{k+1}^\circ$ such that $A_{k+1}$ strongly deformation retracts onto $S_k$ and $S_k\setminus A_k$ is empty or a totally real open disk.
\end{lemma}

\begin{proof}
In a noncritical step take $S_k=A_k$ and use the gradient flow. In a critical step use \eqref{eq:normalform} and put
\[
M=\{x_1^2+\cdots+x_i^2\le c,\ y=0,\ x_j=0\ (j>i)\},\qquad S_k=A_k\cup M.
\]
The totally real disk $M$ meets $A_k$ along $\partial M$. Flow down to the sublevel set at $\rho(p)+c$ and apply the Morse handle retraction onto $A_k\cup M$ \cite[p.~257]{Fo3} (see also \cite[\S3]{DF2}). For $i>0$ the $\cO(X)$-convexity of this union follows from \cite[proof of Lemma 6.6]{Fo1}. For $i=0$ we use the fact that adjoining a point to an $\cO(X)$-convex compact set preserves $\cO(X)$-convexity. In all cases $S_k$ is a Stein compact and hence strongly admissible with core $A_k$, whose interior need not be connected \cite[Definition 5]{FFW}.
\end{proof}

For $k\ge1$ put
\[
Z_k\coloneqq\cA(S_k,Y)=\{f\in\cC(S_k,Y): f|_{A_k^\circ}\in\cO(A_k^\circ,Y)\}.
\]

\begin{lemma}\label[lemma]{lem:l2}
The spaces $U_k,V_k$ for $k\ge0$ and $Z_k$ for $k\ge1$ are $\ell^2$-manifolds.
\end{lemma}

\begin{proof}
For $j\ge1$, $\cA(A_j,Y)$ is a separable Banach manifold by \cref{thm:approx}, applied componentwise.
Its local model at $f$ is the separable Banach space of continuous sections of $f^*TY$ over $A_j$ that are holomorphic on $A_j^\circ$ \cite[Corollary~4.4]{DF1}.
Differentiating a dominating spray \cite[Corollary~4.2]{DF1} in a suitable parameter direction gives a section $s$ nonzero at some $x_0\in A_j^\circ$.
Multiplying $s$ by powers of a holomorphic function on $X$ nonconstant on the component containing $x_0$ shows that the model space is infinite-dimensional.
For $V_0=\cC(A_1,Y)$ the local models are the spaces of all continuous sections of $f^*TY$ over $A_1$ (see \cref{subsec:restriction}).
These too are separable and infinite-dimensional, since $A_1$ is a closed ellipsoid and $f^*TY$ is therefore trivial.
By the Anderson--Kadec theorem (see \cref{subsec:anr}), each of these model spaces is homeomorphic to $\ell^2$.
Thus $U_k=\cA(A_{k+1},Y)$ for $k\ge0$ and $V_0$ are $\ell^2$-manifolds.

Fix $k\ge1$ and let $Q$ be either $S_k$ or $A_{k+1}$. Apply \cref{lem:restriction} with $P=A_k$ and $P'=Q\cap\{\rho\le b_k+\delta\}$. For small $\delta>0$ the gradient retraction of the full sublevel set onto $A_k$ restricts to a retraction of $P'$. The inverse image of $\cA(A_k,Y)$ under restriction from $\cC(Q,Y)$ is $Z_k$ or $V_k$, respectively. Thus both spaces are separable and locally products of an open subset of an $\ell^2$-manifold with a separable completely metrizable ANR, by the remarks after \cref{lem:restriction}. Now apply \cref{lem:product}.
\end{proof}

\section{Extending families of holomorphic maps}\label{sec:extension}

Fix $k\ge1$ and write $A=A_{k+1}$, $S=S_k$, $U=U_k$, $Z=Z_k$, and $r\colon U\to Z$ for restriction. For all sufficiently small $\eta>0$ the interval $[b_{k+1},b_{k+1}+\eta]$ contains no critical value. The Stein open sets
\[
\Omega_\eta\coloneqq\{\rho<b_{k+1}+\eta\}
\]
then form a neighborhood basis of $A$. Each $\Omega_\eta$ strongly deformation retracts onto $S$ by the gradient flow down to $A$ followed by the retraction of \cref{lem:critfacts}. Also, $S$ is $\cO(\Omega_\eta)$-convex since it is $\cO(X)$-convex.

For $\varphi\in Z$ and $s>0$ let $B_Z(\varphi,s)$ denote the open $d_S$-ball in $Z$ and put
\[
\mathcal H_\eta(\varphi,s)
  \coloneqq\{h\in\cO(\Omega_\eta,Y):h|_S\in B_Z(\varphi,s)\}.
\]
We use the compact-open topology on $\cO(\Omega_\eta,Y)$. Write $D^{n+1}$ for the closed unit ball in $\R^{n+1}$ and $\mathbb S^n$ for its boundary.

\begin{lemma}\label[lemma]{lem:holfill}
For every $\varphi\in Z$ and $\varepsilon>0$ there is $0<\delta<\varepsilon$ such that, for every $\Omega_\eta$ as above, $\mathcal H_\eta(\varphi,\delta)$ is nonempty and every continuous map
\[
f\colon\mathbb S^n\to\mathcal H_\eta(\varphi,\delta),\qquad n\ge0,
\]
extends to a continuous map $D^{n+1}\to\mathcal H_\eta(\varphi,\varepsilon)$.
\end{lemma}

\begin{proof}
By \cref{thm:approx}~(b) choose a Stein neighborhood $W$ of the graph $\Gamma_\varphi$ of $\varphi$ in $X\times Y$. Take a proper holomorphic embedding $j\colon W\to\C^m$ and a holomorphic retraction $R\colon V\to j(W)$ from an open neighborhood $V$ of $j(W)$ \cite[Theorems 2.4.1 and 3.3.3]{Fo3} (cf.\ \cite[proof of Lemma 3]{FFW}). Let $G$ be the open set of all $(t,x,a,b)\in[0,1]\times X\times Y^2$ such that
\[
(x,a),(x,b)\in W,\qquad (1-t)j(x,a)+t j(x,b)\in V.
\]
By compactness of $[0,1]\times\Gamma_\varphi$ and continuity, there is $0<\delta<\varepsilon/2$ such that for every $x\in S$, $t\in[0,1]$, and $a,b\in Y$ with $|a-\varphi(x)|,|b-\varphi(x)|<\delta$, we have $(t,x,a,b)\in G$ and the formula
\[
T_t(x,a,b)\coloneqq(\pr_Y\circ j^{-1}\circ R)\big((1-t)j(x,a)+t j(x,b)\big)
\]
defines a point of $Y$ satisfying $|T_t(x,a,b)-\varphi(x)|<\varepsilon/2$. Indeed, the formula is continuous on all of $G$ and gives $T_t(x,a,a)=a$, in particular for $a=\varphi(x)$. For each fixed $t$ it is holomorphic in $(x,a,b)$, and we have $T_0(x,a,b)=a$ and $T_1(x,a,b)=b$.

Fix $\Omega=\Omega_\eta$. For any open neighborhood $N$ of $S$ in $\Omega$ we can deform $\Omega$ into $N$ while fixing a neighborhood of $S$. Indeed, let $D_t$ be a strong deformation retraction of $\Omega$ onto $S$. The open set $\{(t,x)\in[0,1]\times\Omega:D_t(x)\in N\}$ contains $[0,1]\times S$, so by the tube lemma it contains $[0,1]\times N'$ for some open neighborhood $N'$ of $S$. Take a continuous $\chi\colon\Omega\to[0,1]$ vanishing near $S$ and equal to $1$ off $N'$. Then
\[
P_t(x)=D_{t\chi(x)}(x)
\]
fixes a neighborhood of $S$ and satisfies $P_1(\Omega)\subset N$.

By \cref{thm:approx}~(a) choose $h$ holomorphic on some such $N$ with $d_S(h,\varphi)<\delta/2$. Since $h\circ P_1$ agrees with $h$ near $S$, Oka approximation on $S$ within $\delta/2$ gives a member of $\mathcal H_\eta(\varphi,\delta)$.

Now let $f$ be as in the statement. Fix $\omega_0\in\mathbb S^n$ and put $K=[0,1]\times\mathbb S^n$. Since $\Omega$ is locally compact, evaluation is continuous in the compact-open topology. Thus the map
\[
K\times\Omega\longrightarrow [0,1]\times X\times Y^2,\qquad
(t,\omega,x)\longmapsto\big(t,x,f(\omega_0)(x),f(\omega)(x)\big)
\]
is continuous. The inverse image $G_f$ of $G$ is open and contains $K\times S$ by the choice of $\delta$. Since $K$ is compact, again by the tube lemma, there is an open neighborhood $N$ of $S$ with $K\times N\subset G_f$. For $(t,\omega,x)\in K\times N$ we can now set
\[
\alpha(t\omega,x)\coloneqq T_t\big(x,f(\omega_0)(x),f(\omega)(x)\big).
\]
Since the value at $t=0$ is $f(\omega_0)(x)$, independent of $\omega$, this formula descends to a continuous map $\alpha\colon D^{n+1}\times N\to Y$, holomorphic in $x$.

Using $P_t$ for this $N$, define $F\colon D^{n+1}\times\Omega\to Y$ by
\[
F(t\omega,x)=
\begin{cases}
\alpha(2t\omega,P_1(x)) & 0\le t\le1/2,\\
f(\omega)(P_{2-2t}(x)) & 1/2\le t\le1.
\end{cases}
\]
The formulas agree at $t=1/2$, so $F$ is continuous. It agrees with $f$ on the parameter boundary and is holomorphic in $x$ on a common neighborhood of $S$ where every $P_t$ is the identity. On $S$ its distance from $\varphi$ is less than $\varepsilon/2$. Apply POPAI \cite[Theorem 5.4.4]{Fo3} to the trivial bundle $\Omega\times Y\to\Omega$ with parameter pair $(D^{n+1},\mathbb S^n)$, keeping the boundary fixed and approximating on $S$ within $\varepsilon/2$. The resulting family is the required extension.
\end{proof}

\section{Fine homotopy equivalences}\label{sec:fhe}

We keep the notation of \cref{sec:extension} and first treat the restriction from $V_k$.

\begin{proposition}\label[proposition]{prop:rS}
For every $k\ge1$ the restriction $r_S\colon V_k\to Z_k$ is shrinkable. In particular, it is a fine homotopy equivalence.
\end{proposition}

\begin{proof}
Let $D_t$ be a strong deformation retraction of $A$ onto $S$ (\cref{lem:critfacts}). Then $\psi(f)=f\circ D_1$ defines a section of $r_S$, and $v\mapsto v\circ D_t$ joins $\mathrm{id}_{V_k}$ to $\psi\circ r_S$. It preserves the restriction to $S$ and hence holomorphy on $A_k^\circ$.
\end{proof}

\begin{lemma}\label[lemma]{lem:localcriterion}
Let $p\colon E\to B$ be a continuous map between metrizable ANRs with $p(E)$ dense in $B$. Suppose that for every $b\in B$ and every open neighborhood $W$ of $b$ there is an open neighborhood $V$ of $b$ contained in $W$ such that, for every $n\ge0$, every map $\mathbb S^n\to p^{-1}(V)$ extends to a map $D^{n+1}\to p^{-1}(W)$. Then $p$ is a fine homotopy equivalence.
\end{lemma}

\begin{proof}
For each $n$, the hypothesis gives the required extensions in $p^{-1}(W)$ in all dimensions below $n$. In dimension $n$, composing the extension with $p$ gives an extension of the projected map in $W$. Thus $p$ is a local $\infty$-connection in the sense of Sakai, and the conclusion follows from \cite[Theorem 7.4.3, (e) implies (a)]{Sa}.
\end{proof}

Since $\delta$ in \cref{lem:holfill} is independent of $\eta$, we can choose $\Omega_\eta$ after approximating the given family on $A$.

\begin{lemma}\label[lemma]{lem:smallinverse}
Fix $\varphi\in Z$ and put $E_s=r^{-1}(B_Z(\varphi,s))$ for $s>0$. Given $\varepsilon>0$, choose $\delta$ as in \cref{lem:holfill}. Then $E_\delta$ is nonempty and every map $\mathbb S^n\to E_\delta$, $n\ge0$, is null-homotopic in $E_\varepsilon$.
\end{lemma}

\begin{proof}
Restriction to $A$ maps $\mathcal H_\eta(\varphi,s)$ into $E_s$, so nonemptiness follows from \cref{lem:holfill}. Let $f\colon\mathbb S^n\to E_\delta$ be continuous. By \cref{thm:approx}~(c) applied to $A$ we can approximate $f$ uniformly in $d_A$ by
\[
\omega\longmapsto h(\omega)|_A,\qquad h\colon\mathbb S^n\to\cO(\Omega_\eta,Y)
\]
for some sufficiently small $\eta>0$ (recall that $\Omega_\eta$'s form a neighborhood basis for $A$). Since $E_\delta$ is open in the ANR $U$ (\cref{lem:l2}), compactness of $\mathbb{S}^n$ and \cref{rem:anr}~\ref{A2}, applied to the open cover ${\{E_\delta,U\setminus f(\mathbb S^n)\}}$ of $U$, allow us to take the approximation so close that the displayed map takes values in $E_\delta$ and is homotopic to $f$ there.

Now $h$ takes values in $\mathcal H_\eta(\varphi,\delta)$. By \cref{lem:holfill} it extends over $D^{n+1}$ in $\mathcal H_\eta(\varphi,\varepsilon)$. Restriction to $A$ gives a null-homotopy of the approximating map in $E_\varepsilon$, and the preceding homotopy gives the assertion for $f$.
\end{proof}

\begin{proposition}\label[proposition]{prop:r}
For every $k\ge1$ the restriction $r\colon U_k\to Z_k$ is a fine homotopy equivalence.
\end{proposition}

\begin{proof}
The restriction $r$ is continuous, and $U$ and $Z$ are ANRs by \cref{lem:l2}.
Fix $\varphi\in Z$ and an open neighborhood $W$ of $\varphi$.
Choose $\varepsilon>0$ with $B_Z(\varphi,\varepsilon)\subset W$ and $0<\delta<\varepsilon$ as in \cref{lem:smallinverse}.
By that lemma, $V=B_Z(\varphi,\delta)$ has nonempty preimage under $r$.
Thus $W$ meets $r(U)$, proving that $r(U)$ is dense in $Z$.

By \cref{lem:smallinverse}, every map $\mathbb S^n\to r^{-1}(V)$ is null-homotopic in $r^{-1}(B_Z(\varphi,\varepsilon))\subset r^{-1}(W)$.
Since $D^{n+1}$ is the cone on $\mathbb S^n$, the map extends to a map $D^{n+1}\to r^{-1}(W)$.
Now apply \cref{lem:localcriterion}.
\end{proof}

\section{Proof of the main theorem}\label{sec:proof}

\begin{theorem}\label[theorem]{thm:main-restated}
\MainTheoremStatement
\end{theorem}

\begin{proof}
By the last paragraph of \cref{subsec:proofA}, it suffices to construct homotopies $H_t$ and $R_t$ $(t\in[0,1])$ of maps $\cC(X,Y)\to\cC(X,Y)$ with the properties in \cref{thm:A}, where $E_\infty$ and $F_\infty$ are replaced by $\cC(X,Y)$ and $\cO(X,Y)$.

The spaces $\cC(X,Y)$ and $\cO(X,Y)$ are the products of the corresponding spaces for the connected components of $X$, since a compact subset of $X$ meets only finitely many components. For connected $X$ they are the disjoint unions, as open and closed subsets, of the corresponding spaces for the connected components of $Y$. These decompositions are compatible with $\iota$, and homotopies $H_t$ and $R_t$ as above for the factors of a product, or for the pieces of a disjoint union, combine to homotopies of the same kind. So we may assume that $X$ and $Y$ are connected. If $\dim X=0$ or $\dim Y=0$, then $X$ or $Y$ is a point and $\cO(X,Y)=\cC(X,Y)$. So we may assume $\dim X\ge1$ and $\dim Y\ge1$.

We consider the inverse system of \cref{subsec:exhaustion}. Its limits $E_\infty$ and $F_\infty$ are identified with $\cC(X,Y)$ and $\cO(X,Y)$, and the inclusion $F_\infty\hookrightarrow E_\infty$ with $\iota$. By \cref{thm:A} it suffices to show that every $p_k$ is locally trivial, that $U_k$ and $V_k$ are ANRs, and that condition \ref{T2} of \cref{thm:A} holds. The spaces $U_k$ and $V_k$ are $\ell^2$-manifolds by \cref{lem:l2}, hence ANRs.

\emph{Local triviality.} For $k=0$ there is nothing to prove. Let $k\ge1$ and choose $\delta>0$ such that $b_k+\delta<b_{k+1}$ and $[b_k,b_k+\delta]$ contains no critical value of $\rho\colon X\to\R$. Then $\{\rho\le b_k+\delta\}$ is a compact neighborhood of $A_k$ in $A_{k+1}$ that retracts onto $A_k$. Hence $p_k$ is locally trivial by \cref{lem:restriction}.

\emph{Condition \ref{T2} of \cref{thm:A} for $k=0$.} We apply \cref{thm:B}~(ii) to the constant map $c\colon Y\to F_0$ and the evaluation $a\colon V_0=\cC(A_1,Y)\to Y$, $a(v)\coloneqq v(p_0)$, so that $a\circ\iota_0$ is the evaluation at $p_0$ on $U_0=\cA(A_1,Y)$. The connected manifold $Y$ is a separable completely metrizable ANR, and $V_0$ and $U_0$ are $\ell^2$-manifolds by \cref{lem:l2}. The maps $a$ and $a\circ\iota_0$ are shrinkable: the constant maps give a section $s$, and in the chart of \cref{subsec:exhaustion} the homotopy $h_t(u)\coloneqq u((1-t)\,\cdot)$ $(t\in[0,1])$ joins the identity to $s\circ a$, preserves $\cA(A_1,Y)$, and does not change the value at $p_0$.

\emph{Condition \ref{T2} of \cref{thm:A} for $k\ge1$.} We apply \cref{thm:B}~(i) with $Z\coloneqq Z_k$, the restriction $c\colon Z_k\to\cA(A_k,Y)=F_k$, and the restriction $a\coloneqq r_S\colon V_k\to Z_k$, so that $a\circ\iota_k$ is the restriction $r\colon U_k\to Z_k$. The spaces $V_k$, $U_k$, and $Z_k$ are $\ell^2$-manifolds by \cref{lem:l2}, the map $r_S$ is shrinkable by \cref{prop:rS}, and $r$ is a fine homotopy equivalence by \cref{prop:r}.
\end{proof}

\begin{remark}\label[remark]{rem:notoka}
The conclusion of \cref{thm:main}, even for all Stein manifolds $X$, does not imply that $Y$ is Oka. Let $Y\coloneqq\D\times\C$, which is not Oka \cite[p.~321]{Fo3}, and let $X$ be a Stein manifold with $\dim X\ge1$. Then $\cO(X,Y)=\cO(X,\D)\times\cO(X,\C)$ and $\cC(X,Y)=\cC(X,\D)\times\cC(X,\C)$, compatibly with $\iota$. The four factors are convex subsets of the locally convex metrizable space $\cC(X,\C)$, hence absolute retracts \cite[Corollary 4.2]{Du1}. They are separable and completely metrizable, since $\cO(X,\C)$ and $\cC(X,\C)$ are Fr\'echet spaces and $\cO(X,\D)$ and $\cC(X,\D)$ are $G_\delta$-subsets of them. Moreover, $\cO(X,\C)$ and $\cC(X,\C)$ are infinite-dimensional, hence homeomorphic to $\ell^2$ (Anderson and Kadec, see \cite[Appendix to \S6]{To2}). By \cref{lem:product}, $\cO(X,Y)$ and $\cC(X,Y)$ are contractible $\ell^2$-manifolds, hence homeomorphic to $\ell^2$ by Henderson's theorem (see \cite[proof of Theorem 6.1]{To2}). In particular, $\iota$ is homotopic to a homeomorphism. Since $\cO(X,\D)$ is an absolute retract and a closed subset of $\cC(X,\D)$, there is a retraction $r\colon\cC(X,\D)\to\cO(X,\D)$, and $(1-t)f+t\,r(f)$ $(t\in[0,1])$ defines a strong deformation retraction of $\cC(X,\D)$ onto $\cO(X,\D)$. The same holds for $\C$ in place of $\D$. So $\cO(X,Y)$ is a strong deformation retract of $\cC(X,Y)$, and $\iota$ is a cofibration by the argument at the end of \cref{subsec:proofA}. For $Y=\D$ the same argument gives a strong deformation retraction, although $\cO(X,\D)$ and $\cC(X,\D)$ are not homeomorphic when $X$ is connected. Indeed, $K\coloneqq\{f\in\cO(X,\C):|f|\le1\}$ is compact by Montel's theorem. For any $x_0\in X$, the maximum principle gives $\cO(X,\D)=\{f\in K:|f(x_0)|<1\}$, so $\cO(X,\D)$ is locally compact. Postcomposition with a homeomorphism $\D\to\C$ identifies $\cC(X,\D)$ with $\cC(X,\C)$, which is homeomorphic to $\ell^2$ and hence not locally compact. Oka manifolds are characterized by properties involving approximation, such as the convex approximation property \cite[Proposition 5.15.1]{Fo3}.
\end{remark}

\section{Naturality}\label{sec:natural}

Let $\Stn$ be the category of Stein manifolds and holomorphic maps, $\Oka$ the category of Oka manifolds and holomorphic maps, $\Top$ the category of topological spaces, and $\mathrm{Ho}(\Top)$ its homotopy category. Morphisms $g_0\colon X'\to X$ in $\Stn$ and $h_0\colon Y\to Y'$ in $\Oka$ induce the map
\[
T\colon\cC(X,Y)\to\cC(X',Y'),\qquad T(f)\coloneqq h_0\circ f\circ g_0,
\]
which maps $\cO(X,Y)$ into $\cO(X',Y')$. In this way $\cC$ and $\cO$ are functors $\Stn^{\mathrm{op}}\times\Oka\to\Top$, and the inclusions $\iota_{X,Y}\colon\cO(X,Y)\hookrightarrow\cC(X,Y)$ form a natural transformation $\iota\colon\cO\to\cC$. For every pair $(X,Y)$ we fix a strong deformation retraction $R_t\colon\cC(X,Y)\to\cC(X,Y)$ $(t\in[0,1])$ of $\cC(X,Y)$ onto $\cO(X,Y)$ (\cref{cor:sdr}) and denote by $r_{X,Y}\colon\cC(X,Y)\to\cO(X,Y)$ the retraction with $R_1=r_{X,Y}$. We also fix a homeomorphism $\Psi_{X,Y}\colon\cC(X,Y)\to\cO(X,Y)$ such that $\iota_{X,Y}\circ\Psi_{X,Y}$ is homotopic to $\mathrm{id}_{\cC(X,Y)}$, for instance the inverse of a homeomorphism homotopic to $\iota_{X,Y}$ (\cref{thm:main}).

\begin{proposition}\label[proposition]{prop:natural}
\begin{enumerate}[label=(\alph*)]
\item The maps $r_{X,Y}$ form a natural transformation $r\colon\cC\to\cO$ of functors $\Stn^{\mathrm{op}}\times\Oka\to\mathrm{Ho}(\Top)$, and $r$ is inverse to $\iota$. More precisely, in the above situation $r_{X',Y'}\circ T$ and $T\circ r_{X,Y}$ are homotopic through maps $\cC(X,Y)\to\cO(X',Y')$ by a homotopy that is constant on $\cO(X,Y)$.
\item The maps $\Psi_{X,Y}$ and $r_{X,Y}$ are homotopic through maps $\cC(X,Y)\to\cO(X,Y)$. In particular, the homeomorphisms $\Psi_{X,Y}$ also form a natural transformation $\cC\to\cO$ of functors into $\mathrm{Ho}(\Top)$, and it coincides with $r$.
\end{enumerate}
\end{proposition}

\begin{proof}
(a) The homotopy $r_{X',Y'}\circ T\circ R_t\colon\cC(X,Y)\to\cO(X',Y')$ $(t\in[0,1])$ yields the desired homotopy. That $r$ is inverse to $\iota$ is trivial.

(b) Let $H_t\colon\cC(X,Y)\to\cC(X,Y)$ $(t\in[0,1])$ be a homotopy from $\iota_{X,Y}\circ\Psi_{X,Y}$ to $\mathrm{id}_{\cC(X,Y)}$. Then $r_{X,Y}\circ H_t$ is a homotopy through maps into $\cO(X,Y)$ from $r_{X,Y}\circ\iota_{X,Y}\circ\Psi_{X,Y}=\Psi_{X,Y}$ to $r_{X,Y}$. The rest follows from (a).
\end{proof}

In particular, the homotopy classes of $r_{X,Y}$ and $\Psi_{X,Y}$ do not depend on the choices, since both are the inverse of $\iota_{X,Y}$ in $\mathrm{Ho}(\Top)$.

\begin{remark}\label[remark]{rem:strict}
The natural transformations in \cref{prop:natural} cannot be realized in $\Top$. Assume $\dim X\ge1$, so that $\cC(X)\ne\cO(X)$, where $\cC(X)\coloneqq\cC(X,\C)$ and $\cO(X)\coloneqq\cO(X,\C)$.
(i) \emph{Retractions, in $X$.} Let $x\in X$ and let $g_0\colon X'\to X$ be the constant map with value $x$. Then $T(f)$ is the constant map with value $f(x)$, which is holomorphic, so $r_{X',Y}(T(f))=T(f)$. Thus $r_{X',Y}\circ T=T\circ r_{X,Y}$ would give $r_{X,Y}(f)(x)=f(x)$ for all $x$, that is, $r_{X,Y}=\mathrm{id}$, which is impossible for $Y=\C$.
(ii) \emph{Retractions, in $Y$.} Suppose $r_{X,Y'}(h_0\circ f)=h_0\circ r_{X,Y}(f)$ when $h_0$ is one of the projections $\C^2\to\C$ or the addition or multiplication $\C^2\to\C$. Applying this to $(f_1,f_2)\in\cC(X,\C^2)$ shows that $r\coloneqq r_{X,\C}$ is a ring homomorphism $\cC(X)\to\cO(X)$ that fixes $\cO(X)$, in particular the constants. Fix $x\in X$, write $\chi(f)\coloneqq r(f)(x)$, and let $h=(h_1,\dots,h_N)\colon X\to\C^N$ be a holomorphic embedding \cite[Theorem 2.4.1]{Fo3}. For $f\in\cC(X)$ let $g\coloneqq f-\chi(f)$ and $u\coloneqq g\bar g+\sum_k(h_k-h_k(x))\overline{(h_k-h_k(x))}$. Since $\chi$ is multiplicative, $\chi(g)=0$, and $\chi(h_k)=h_k(x)$, we get $\chi(u)=0$. If $u$ had no zero, then $1=\chi(u)\chi(1/u)=0$. Hence $u(p)=0$ for some $p$, so $h(p)=h(x)$, $p=x$, and $f(x)=\chi(f)=r(f)(x)$. Thus $r=\mathrm{id}$, a contradiction.
(iii) \emph{Homeomorphisms.} Suppose $\Psi_{X',Y}\circ T=T\circ\Psi_{X,Y}$ for the constant map $g_0$ in (i) with $X'$ a point. Then $\phi\coloneqq\Psi_{X',Y}$ is a homeomorphism of $Y=\cC(X',Y)$, and $\Psi_{X,Y}(f)=\phi\circ f$ for all $f\in\cC(X,Y)$. For $Y=\C$ and $f\coloneqq\phi^{-1}\circ g$ with $g\in\cC(X)\setminus\cO(X)$ this contradicts $\Psi_{X,Y}(f)\in\cO(X)$.
\end{remark}

\section*{Acknowledgements}
The authors thank their supervisor Yuta Kusakabe for many helpful discussions and valuable comments. The authors were supported by the WISE Program (MEXT) at Kyushu University.

\section*{AI disclosure}

The authors used Claude (Anthropic), ChatGPT (OpenAI), and Codex \mbox{(OpenAI)} to develop and refine the proofs, particularly the construction of controlled homotopies and the comparison of inverse limits. They also used Claude and Codex to search the literature and to draft and revise the manuscript. The authors have checked the
mathematical content and take full responsibility for the final version of the paper.


\begin{thebibliography}{FFW}
\frenchspacing

\bibitem[Br]{Br}
M.~Brown, \href{https://doi.org/10.1090/S0002-9939-1960-0115157-4}{\emph{Some applications of an approximation theorem for inverse limits}}, Proc.\ Amer.\ Math.\ Soc.\ \textbf{11} (1960), 478--483.

\bibitem[Do]{Do}
A.~Dold, \href{https://doi.org/10.2307/1970341}{\emph{Partitions of unity in the theory of fibrations}}, Ann.\ of Math.\ (2) \textbf{78} (1963), 223--255.

\bibitem[DF1]{DF1}
B.~Drinovec Drnov\v{s}ek, F.~Forstneri\v{c}, \href{https://doi.org/10.1515/FORUM.2008.039}{\emph{Approximation of holomorphic mappings on strongly pseudoconvex domains}}, Forum Math.\ \textbf{20} (2008), 817--840.

\bibitem[DF2]{DF2}
B.~Drinovec Drnov\v{s}ek, F.~Forstneri\v{c}, \href{https://doi.org/10.1353/ajm.0.0106}{\emph{Strongly pseudoconvex domains as subvarieties of complex manifolds}}, Amer.\ J.\ Math.\ \textbf{132} (2010), 331--360.

\bibitem[Du1]{Du1}
J.~Dugundji, \href{https://doi.org/10.2140/pjm.1951.1.353}{\emph{An extension of Tietze's theorem}}, Pacific J.\ Math.\ \textbf{1} (1951), 353--367.

\bibitem[Du2]{Du2}
J.~Dugundji, \href{https://www.numdam.org/item/CM_1956-1958__13__229_0/}{\emph{Absolute neighborhood retracts and local connectedness in arbitrary metric spaces}}, Compositio Math.\ \textbf{13} (1956--1958), 229--246.

\bibitem[Fe]{Fe}
S.~Ferry, \href{https://doi.org/10.2307/1971161}{\emph{The homeomorphism group of a compact Hilbert cube manifold is an ANR}}, Ann.\ of Math.\ (2) \textbf{106} (1977), 101--119.

\bibitem[FFW]{FFW}
J.~E.~Forn{\ae}ss, F.~Forstneri\v{c}, E.~F.~Wold, \href{https://doi.org/10.1007/978-3-030-40120-7_5}{\emph{Holomorphic approximation: the legacy of Weierstrass, Runge, Oka--Weil, and Mergelyan}}, in: D.~Breaz, M.~Th.~Rassias (eds.), Advancements in Complex Analysis, Springer, Cham, 2020, 133--192.

\bibitem[Fo1]{Fo1}
F.~Forstneri\v{c}, \href{https://doi.org/10.1007/BF02392963}{\emph{Noncritical holomorphic functions on Stein manifolds}}, Acta Math.\ \textbf{191} (2003), 143--189.

\bibitem[Fo2]{Fo2}
F.~Forstneri\v{c}, \href{https://doi.org/10.4310/AJM.2007.v11.n1.a11}{\emph{Manifolds of holomorphic mappings from strongly pseudoconvex domains}}, Asian J.\ Math.\ \textbf{11} (2007), 113--126.

\bibitem[Fo3]{Fo3}
F.~Forstneri\v{c}, \href{https://doi.org/10.1007/978-3-319-61058-0}{\emph{Stein Manifolds and Holomorphic Mappings. The Homotopy Principle in Complex Analysis}}, 2nd ed., Ergeb.\ Math.\ Grenzgeb.\ (3) \textbf{56}, Springer, Cham, 2017.

\bibitem[Fo4]{Fo4}
F.~Forstneri\v{c}, \href{https://doi.org/10.1070/IM8980}{\emph{Immersions of open Riemann surfaces into the Riemann sphere}}, Izv.\ Math.\ \textbf{85} (2021), 562--581.

\bibitem[La]{La}
F.~L\'arusson, \href{https://doi.org/10.1090/S0002-9939-2014-12335-5}{\emph{Absolute neighbourhood retracts and spaces of holomorphic maps from Stein manifolds to Oka manifolds}}, Proc.\ Amer.\ Math.\ Soc.\ \textbf{143} (2015), 1159--1167.

\bibitem[Po]{Po}
E.~A.~Poletsky, \href{https://doi.org/10.1515/crelle-2011-0009}{\emph{Stein neighborhoods of graphs of holomorphic mappings}}, J.\ Reine Angew.\ Math.\ \textbf{684} (2013), 187--198.

\bibitem[Sa]{Sa}
K.~Sakai, \href{https://doi.org/10.1007/978-4-431-54397-8}{\emph{Geometric Aspects of General Topology}}, Springer, Tokyo, 2013.

\bibitem[St]{St}
L.~Studer, \href{https://doi.org/10.1007/s00208-019-01918-0}{\emph{A homotopy theorem for Oka theory}}, Math.\ Ann.\ \textbf{378} (2020), 1533--1553.

\bibitem[To1]{To1}
H.~Toru\'nczyk, \href{https://doi.org/10.4064/fm-86-1-53-67}{\emph{Absolute retracts as factors of normed linear spaces}}, Fund.\ Math.\ \textbf{86} (1974), 53--67.

\bibitem[To2]{To2}
H.~Toru\'nczyk, \href{https://doi.org/10.4064/fm-111-3-247-262}{\emph{Characterizing Hilbert space topology}}, Fund.\ Math.\ \textbf{111} (1981), 247--262.

\end{thebibliography}
\end{document}